\documentclass[11pt]{article}
\usepackage[margin=1in]{geometry}
\usepackage{amsmath,amssymb,amsthm,bm}
\usepackage{microtype}
\usepackage[hidelinks]{hyperref}
\hypersetup{
  pdftitle={A Markov reward proof of the phase-type characterization theorem},
  pdfauthor={Oscar Peralta}
}

\newtheorem{theorem}{Theorem}
\newtheorem{lemma}{Lemma}
\theoremstyle{remark}
\newtheorem{remark}{Remark}
\newcommand{\E}{\mathbb E}
\newcommand{\Prob}{\mathbb P}

\title{A Markov reward proof of the phase-type characterization theorem}
\author{Oscar Peralta\thanks{Department of Mathematical Sciences, University of Copenhagen, Universitetsparken 5, DK-2100 Copenhagen \O, Denmark. \href{mailto:opg@math.ku.dk}{opg@math.ku.dk}.}}
\date{}

\begin{document}
\maketitle

\begin{abstract}
We give an elementary probabilistic proof of sufficiency in O'Cinneide's characterization of phase-type distributions. Representing the density as the mean reward of a finite Markov chain, we observe the chain with a delay to replace signed rewards by nonnegative forecasts, and use a first-step equation to extract transition and absorption probabilities.
\end{abstract}


\section{Introduction}

The class of \emph{phase-type} distributions introduced by Neuts~\cite{Neuts} admits two equivalent descriptions. In continuous time, a phase-type law on $(0,\infty)$ is the absorption time of a finite Markov chain with one absorbing state, all other states transient, and initial law supported on the transient states. (A general phase-type law may also have an atom at zero.) Equivalently, by uniformization at a clock rate $c$ at least as large as all exit rates, it is the waiting time until a finite discrete-time absorbing Markov chain, run at the ticks of an independent rate-$c$ Poisson clock, is absorbed; at each tick, a rate-$q$ transition occurs with probability $q/c$, and otherwise the chain remains in its current state. Which densities on $(0,\infty)$ admit such a representation?

\begin{theorem}[O'Cinneide {\cite{OC}}]\label{main}
A probability law on $(0,\infty)$ is phase-type if and only if it has a continuous density $f$ strictly positive on $(0,\infty)$ and its Laplace transform is rational with a unique pole of largest real part (of any order), which is real and negative.
\end{theorem}

Necessity is direct. For sufficiency, O'Cinneide~\cite{OC} used invariant polytopes. The closely related positive realization problem was studied by Farina~\cite{Farina}, with its link to phase-type representations detailed by Commault and Mocanu~\cite{CM}. Maier~\cite{Maier} gave an algebraic construction via the discrete-time characterization. Horv\'ath and Telek~\cite{HT} used the monocyclic representations of Mocanu and Commault~\cite{MC} and appended an Erlang tail to remove negative initial weights. Using uniformization and delay ideas in the spirit of~\cite{HT}, we place negative signs in state rewards rather than in the initial law. This streamlines both the density representation and the positivity analysis, giving a short, self-contained proof using only basic properties of Poisson processes and finite Markov chains.

\section{From rewards to transition probabilities}

Let $J=(J_t)_{t\ge0}$ be a finite continuous-time Markov chain with initial law $\bm{\alpha}$ and an absorbing state reached in finite mean time from every other state, with state rewards $g(i)\in\mathbb{R}$ vanishing at absorption. Write $\E_{\bm{\alpha}}$ for expectation under $\bm{\alpha}$, and $\Prob_i$, $\E_i$ when starting from state $i$.

\begin{lemma}\label{reward}
Suppose $f(t)=\E_{\bm{\alpha}}[g(J_t)]$ is a strictly positive probability density on $(0,\infty)$. If, at some common time $t_0>0$, the mean reward $\E_i[g(J_{t_0})]$ is positive from every transient state $i$, then $f$ is a phase-type density.
\end{lemma}

\begin{proof}
Fix $\lambda>0$ at least as large as all exit rates of $J$, and take $c>\lambda$. We may realize $J$ as $J_t=Y_{N_t}$, where $N=(N_t)_{t\ge0}$ is a rate-$c$ Poisson process and $Y=(Y_n)_{n\ge0}$ is an independent Markov chain with initial law $\bm{\alpha}$ and rate-$c$ uniformization matrix $\bm{P}$. Conditioning on $N_t$ gives
\begin{equation}\label{erlang}
 f(t)=\sum_{n\ge0}\frac{b_n}{c}\,ce^{-ct}\frac{(ct)^n}{n!},
 \qquad b_n=\E_{\bm{\alpha}}[g(Y_n)].
\end{equation}
Since $ce^{-ct}(ct)^n/n!$ is the waiting time density to tick $n+1$ of $N$, it suffices to construct a finite absorbing Markov chain $X=(X_n)_{n\ge0}$ absorbed at tick $n+1$ with probability $b_n/c$.

Because $g$ may have either sign, define the $n$-step \emph{forecast} $h_n(i)=\E_i[g(Y_n)]$. (Here $\bm{P}$, $b_n$, $h_n$, and $k$ below depend on $c$, while $\lambda$ stays fixed.) We first construct $X$ given $c>\lambda$ and an integer $k\ge1$ satisfying
\begin{equation}\label{test}
 b_n\ge0\quad(0\le n<k),\qquad h_k(i)\ge0\quad\text{for all }i,
\end{equation}
and then prove that~\eqref{test} holds for all sufficiently large $c$.

Fix $c>\lambda$ and $k\ge1$ satisfying~\eqref{test}. Introduce $k$ states $d_0,\ldots,d_{k-1}$ disjoint from the state space of $Y$, and let $Z=(Z_n)_{n\ge0}$ be the time-homogeneous Markov chain that steps deterministically $d_0\to\cdots\to d_{k-1}$, moves from $d_{k-1}$ into $Y$ according to $\bm{\alpha}$, and thereafter follows $\bm{P}$. Coupling $Z$ (started at $d_0$) with $Y$ so that $Z_k=Y_0$ gives $Z_n=d_n$ for $n<k$ and $Z_n=Y_{n-k}$ for $n\ge k$. Assign to $Z$ the reward
\[
 w(d_n)=b_n\quad(n<k),\qquad w(i)=h_k(i)\quad\text{for states $i$ of $Y$}.
\]
For $n\ge k$, the Markov property gives $\E[g(Y_n)\mid Y_{n-k}]=h_k(Y_{n-k})$, so for every $n\ge0$,
\begin{equation}\label{forecast}
 w(Z_n)=\E[g(Y_n)\mid Z_n],\qquad \E_{d_0}[w(Z_n)]=b_n.
\end{equation}

Let $\bar g=\max_i|g(i)|$ and let $q_{ij}$ be the transition probabilities of $Z$. We have $0\le w(i)\le\bar g$ by~\eqref{test} and the definition of $\bar g$. Because $Z$ reaches absorption (where $w=0$) in finite mean time from every state, its expected total reward
\[
 v(i)=\E_i\Bigl[\sum_{n\ge0}w(Z_n)\Bigr]=w(i)+\sum_j q_{ij}v(j)
\]
is finite and nonnegative for all $i$ and satisfies the first-step equation above. By~\eqref{test} and~\eqref{forecast}, $b_n\ge0$ for all $n\ge0$, so integrating~\eqref{erlang} term by term yields $v(d_0)=\sum_{n\ge0}b_n=c>0$.

Define a Markov chain $X=(X_n)_{n\ge0}$ on $\{i:v(i)>0\}$ together with an absorbing state. Dividing the first-step equation by $v(i)$, from each non-absorbing state $i$ let $X$ absorb with probability $w(i)/v(i)$ and move to $j$ with probability $q_{ij}v(j)/v(i)$. Since $w,v\ge0$, the first-step equation implies that $v(i)=0$ forces $w(i)=0$ and keeps $Z$ in states of zero value thereafter. Thus, from any non-absorbing state $i_0$ of $X$, every path $i_0,\ldots,i_n=i$ of $Z$ with $v(i)>0$ stays in states of positive value, and its probability under $X$ equals its probability under $Z$ multiplied by
\[
 \prod_{j=1}^n\frac{v(i_j)}{v(i_{j-1})}=\frac{v(i)}{v(i_0)}.
\]
Letting $D$ be the absorption tick of $X$ and summing over the state at tick $n$ gives
\[
 \Prob_{i_0}(D=n+1)=\sum_{i:v(i)>0}\Prob_{i_0}(Z_n=i)\frac{v(i)}{v(i_0)}\frac{w(i)}{v(i)}
             =\frac{\E_{i_0}[w(Z_n)]}{v(i_0)}.
\]
Summing over $n\ge0$ yields $\Prob_{i_0}(D<\infty)=v(i_0)/v(i_0)=1$, so every non-absorbing state of $X$ is transient. Starting $X$ at $d_0$ gives $\Prob_{d_0}(D=n+1)=b_n/c$ by~\eqref{forecast}, and running $X$ on an independent rate-$c$ Poisson clock yields a finite continuous-time absorbing Markov chain whose absorption time has density $f$ by~\eqref{erlang}.

It remains to verify~\eqref{test} for sufficiently large $c$. Approximating $b_n$ by $f(n/c)$ does not by itself control small $n/c$ when $f(0+)=0$, so we first find $\delta\in(0,t_0)$, independent of $c$, such that $b_n\ge0$ whenever $n/c\le\delta$. Let $\tilde{\bm{P}}$ be the rate-$\lambda$ uniformization matrix of $J$, let $\tilde{Y}=(\tilde{Y}_j)_{j\ge0}$ be a Markov chain with initial law $\bm{\alpha}$ and transition matrix $\tilde{\bm{P}}$, and set $\tilde b_j=\E_{\bm{\alpha}}[g(\tilde{Y}_j)]$ (independent of $c$). With $p=\lambda/c$, we have $\bm{P}=(1-p)\bm{I}+p\tilde{\bm{P}}$, since off-diagonal entries scale by $p$ and both matrices have unit row sums. Equivalently, at each step $Y$ moves according to $\tilde{\bm{P}}$ independently with probability $p$ and otherwise remains in its current state, so $Y_n$ has the same law as $\tilde{Y}_{B_n}$ for $B_n\sim\mathrm{Bin}(n,p)$ independent of $\tilde{Y}$. Conditioning on $B_n$ and applying rate-$\lambda$ uniformization to $J$ give
\[
 b_n=\E[\tilde b_{B_n}],\qquad
 f(t)=\sum_{j\ge0}\tilde b_j\,e^{-\lambda t}\frac{(\lambda t)^j}{j!}.
\]
Strict positivity of $f$ near zero forces the first nonzero coefficient $\tilde b_\nu$ to be positive (here $\nu$ is the order of the zero of $f$ at $0$, with $\tilde b_\nu=f^{(\nu)}(0+)/\lambda^\nu$). If $n<\nu$, then $b_n=0$. For $n\ge\nu$, viewing $B_n$ as the number of successes in $n$ independent $\mathrm{Bernoulli}(p)$ trials and conditioning on the index of the $\nu$th success (index $0$ if $\nu=0$) leaves at most $n-\nu$ remaining independent trials, so the union bound gives $\Prob(B_n>\nu\mid B_n\ge\nu)\le(n-\nu)p\le np$. Since $|\tilde b_j|\le\bar g$ implies $\tilde b_j-\tilde b_\nu\ge-2\bar g$, separating the event $\{B_n=\nu\}$ from $\{B_n>\nu\}$ yields
\begin{align*}
 \E[\tilde b_{B_n}\mid B_n\ge\nu]
 &=\tilde b_\nu+\E\bigl[(\tilde b_{B_n}-\tilde b_\nu)\mathbf{1}_{\{B_n>\nu\}}\mid B_n\ge\nu\bigr] \\
 &\ge\tilde b_\nu-2\bar g\,\Prob(B_n>\nu\mid B_n\ge\nu)
  \ge\tilde b_\nu-2\bar g np
  =\tilde b_\nu-2\bar g\lambda\frac{n}{c}.
\end{align*}
Choose $\delta\in(0,t_0)$ so that $2\bar g\lambda\delta<\tilde b_\nu$. Since $\tilde b_j=0$ for $j<\nu$, we obtain $b_n\ge0$ whenever $n/c\le\delta$, uniformly in $c>\lambda$.

Now set $k=\lceil ct_0\rceil$. At each tick, $Y$ changes state with probability at most $\lambda/c$, so $|h_{j+1}(i)-h_j(i)|\le2\bar g\lambda/c$. By independence of $Y$ and $N$, $\E_i[g(J_{n/c})]=\E[h_{N_{n/c}}(i)]$. Since $N_{n/c}$ has mean and variance $n$, Cauchy--Schwarz yields, for $n\le k$,
\[
 |h_n(i)-\E_i[g(J_{n/c})]|
 \le\frac{2\bar g\lambda}{c}\E[|N_{n/c}-n|]
 \le\frac{2\bar g\lambda\sqrt n}{c}
 \le\frac{2\bar g\lambda\sqrt k}{c}\longrightarrow0\qquad(c\to\infty).
\]
Because $t\mapsto\E_i[g(J_t)]$ is continuous and $k/c\to t_0$, taking $n=k$ gives $h_k(i)\to\E_i[g(J_{t_0})]>0$ for every transient state $i$, while $h_k$ vanishes at absorption. Averaging over $\bm{\alpha}$ and using $\min_{[\delta,t_0]}f>0$ shows that $b_n>0$ for all $n$ with $\delta\le n/c<t_0$ once $c$ is sufficiently large. Since $n<k$ is equivalent to $n/c<t_0$ for integer $n$, choosing $c$ sufficiently large establishes~\eqref{test}.
\end{proof}

\begin{remark}\label{rem:matrix}
In matrix form, if $\bm{T}$ is the sub-generator of a finite absorbing chain, $\bm{\alpha}$ is a probability row vector, and $\bm{g}$ is a real column vector such that $f(t)=\bm{\alpha}e^{\bm{T}t}\bm{g}$ is a strictly positive probability density on $(0,\infty)$ with $e^{\bm{T}t_0}\bm{g}>\bm{0}$ componentwise for some $t_0>0$, then Lemma~\ref{reward} implies that $f$ is phase-type of order at most $\lceil ct_0\rceil+\dim\bm{T}$ for any admissible $c$ in the proof.
\end{remark}

\section{A reward process for the prescribed density}

\begin{proof}[Proof of sufficiency in Theorem~\ref{main}]
Assume the conditions of Theorem~\ref{main}, and let $-a<0$ be the rightmost pole of the Laplace transform, of order $m$. Because the transform is rational and vanishes as $s\to+\infty$, separating the contribution of $-a$ gives~\cite[Section~4.1.1]{BN}
\begin{equation}\label{pieces}
 f(t)=e^{-at}\left(\sum_{j=0}^{m-1} u_j\frac{(at)^j}{j!}+\rho(t)\right),
 \qquad u_{m-1}>0,
\end{equation}
where $\rho$ is a finite sum of terms $\gamma t^\kappa e^{-\sigma t}\cos(\omega t+\phi)$ with $\sigma>0$, $\omega\ge0$, and $\kappa\in\{0,1,\ldots\}$. Uniqueness of the dominant pole ensures $\sigma>0$ in every term, the pole order gives $u_{m-1}\ne0$, and positivity of $f$ for large $t$ forces $u_{m-1}>0$.

To build a Markov reward process with mean $f(t)$, let $L=(L_t)_{t\ge0}$ be a rate-$a$ Poisson process started at $0$ and stopped at $m$, paying reward $u_j$ at count $j<m$ and $u_m=0$ at absorption. Since $\Prob(L_t=j)=e^{-at}(at)^j/j!$ for $j<m$, its mean reward
\[
 \E[u_{L_t}]=e^{-at}\sum_{j=0}^{m-1}u_j\frac{(at)^j}{j!}
\]
matches the polynomial part of~\eqref{pieces}. Moreover, $\Prob(L_t=0)=e^{-at}$, so if $\Psi=(\Psi_t)_{t\ge0}$ is an independent reward process with $\E[\Psi_t]=\rho(t)$ paid only while $L_t=0$, then $\E[\mathbf{1}_{\{L_t=0\}}\Psi_t]=e^{-at}\rho(t)$.

We construct $\Psi$ from the terms $\gamma t^\kappa e^{-\sigma t}\cos(\omega t+\phi)$ of $\rho$ (suppressing the term index in the parameters). To generate the cosine with finitely many states, let an angle advance in steps of $\theta=2\pi/\ell$ ($\ell\ge3$ integer) at the ticks of a Poisson process $U=(U_t)_{t\ge0}$ started at $0$ with rate $\mu=\omega/\sin\theta$ (so $U_t=0$ if $\omega=0$). The angle cycles through $\ell$ equally spaced positions on the unit circle, and the random jump count gradually spreads its distribution, damping the mean oscillation. Using the Poisson characteristic function and $(1-\cos\theta)/\sin\theta=\tan(\theta/2)$, we obtain
\begin{align*}
 \E[\cos(\theta U_t+\phi)]
 &=\Re\bigl(e^{\mathrm i\phi}\E[e^{\mathrm i\theta U_t}]\bigr)
  =\Re\exp\bigl(\mathrm i\phi+\mu t(e^{\mathrm i\theta}-1)\bigr) \\
 &=\Re\exp\bigl(\mathrm i\phi+\mu t(\cos\theta-1)+\mathrm i\mu t\sin\theta\bigr)
  =e^{-\omega t\tan(\theta/2)}\cos(\omega t+\phi).
\end{align*}
Thus $\mu$ matches the frequency $\omega$, while the induced decay rate $\omega\tan(\theta/2)$ can be made arbitrarily small by choosing $\ell$ large.

Because $\sigma>0$, we can fix $\ell$ so that $\eta=\sigma-\omega\tan(\theta/2)>0$. Introduce an independent rate-$\eta$ Poisson process $W=(W_t)_{t\ge0}$ started at $0$ and pay a reward only when $W_t=\kappa$. Since $\Prob(W_t=\kappa)=e^{-\eta t}(\eta t)^\kappa/\kappa!$, the reward
\[
 \Xi_t=\frac{\gamma \kappa!}{\eta^\kappa}\cos(\theta U_t+\phi)\,\mathbf{1}_{\{W_t=\kappa\}}
 \quad\text{satisfies}\quad
 \E[\Xi_t]=\gamma t^\kappa e^{-\sigma t}\cos(\omega t+\phi).
\]
If $\rho$ has $r>0$ terms, select one uniformly at random at time $0$ and set $\Psi_t=r\Xi_t$ for that term, giving $\E[\Psi_t]=\rho(t)$; if $\rho=0$, take $\Psi_t=0$.

Since $\ell\theta=2\pi$, $\Xi_t$ depends on $U_t$ only through $U_t\bmod\ell$, and on $W_t$ only through $\widehat W_t=\min(W_t,\kappa+1)$, which equals $\kappa$ if and only if $W_t=\kappa$. Define a finite Markov chain $J=(J_t)_{t\ge0}$ that tracks $L_t$ and, while $L_t=0$ and $r>0$, also records the selected term, $U_t\bmod\ell$, and $\widehat W_t$ (evolving independently at the rates of $U$ and $W$, with $\widehat W_t$ absorbed at $\kappa+1$). At the first tick of $L$ (rate $a$), $J$ moves to state $1$, discards the auxiliary coordinates, and follows $L_t$ through $1,\ldots,m$ until absorption at $m$; if $r=0$, then $J=L$. Thus $J$ reaches absorption at $m$ in finite mean time. Let $\bm{\alpha}$ put probability $1/r$ on each state with $L_0=0$, $U_0\bmod\ell=0$, and $\widehat W_0=0$ when $r>0$ (and mass $1$ on $0$ when $r=0$). Viewing $L$ as independent of the auxiliary processes, the state reward
\[
 g(J_t)=u_{L_t}+\mathbf{1}_{\{L_t=0\}}\Psi_t
 \quad\text{satisfies}\quad
 \E_{\bm{\alpha}}[g(J_t)]=\E[u_{L_t}]+e^{-at}\rho(t)=f(t).
\]

Finally, we check the positivity hypothesis of Lemma~\ref{reward}. From any transient state $x$ of $J$ with $L_0=m_0\in\{0,\ldots,m-1\}$, we have $\Prob_x(L_t=m_0+j)=e^{-at}(at)^j/j!$ for $0\le j\le m-1-m_0$ and $u_m=0$. Since the auxiliary reward is absent when $m_0>0$ or $r=0$, and otherwise paid only before the independent rate-$a$ first tick of $L$, multiplying by $e^{at}$ gives
\[
 e^{at}\E_x[g(J_t)]=\sum_{j=0}^{m-1-m_0}u_{m_0+j}\frac{(at)^j}{j!}+\mathbf{1}_{\{m_0=0,\,r>0\}}\E_x[\Psi_t].
\]
When $m_0=0$ and $r>0$, $|\Psi_t|$ is bounded by a constant multiple of $\mathbf{1}_{\{\widehat W_t=\kappa\}}$, and since $\widehat W_t$ is absorbed at $\kappa+1$ in finite time from any starting value, $\Prob_x(\widehat W_t=\kappa)\to0$ and hence $\E_x[\Psi_t]\to0$ as $t\to\infty$. Because the leading coefficient $u_{m-1}a^{m-1-m_0}/(m-1-m_0)!$ is positive, $\E_x[g(J_t)]>0$ for all sufficiently large $t$. By finiteness of the state space, a common $t_0>0$ exists, so Lemma~\ref{reward} shows that $f$ is phase-type.
\end{proof}

\end{document}